\documentclass[12pt,reqno]{amsart}
\usepackage[letterpaper,hmargin=1in,vmargin=0.9in]{geometry}
\usepackage[skip=4pt plus 1pt minus 1pt,indent=0pt]{parskip}
\usepackage{tikz}
\usetikzlibrary{arrows.meta}
\usepackage[hidelinks]{hyperref}
\hypersetup{pdftitle={An elementary proof of Thomass\'e's directed path conjecture},
  pdfauthor={Jake Brukhman}}
\theoremstyle{definition}
\newtheorem{definition}{Definition}
\theoremstyle{plain}
\newtheorem{lemma}[definition]{Lemma}
\newtheorem*{theorem}{Theorem}

\renewenvironment{abstract}
  {\par\normalfont\small\setlength{\parindent}{0pt}%
   \noindent\textsc{\abstractname.}\enspace\ignorespaces}
  {\par\smallskip}

\title[Thomass\'e's directed path conjecture]{An elementary proof of\\
Thomass\'e's directed path conjecture}
\author{Jake Brukhman}
\makeatletter
\renewcommand{\@setauthors}{%
  \begin{center}
    \medskip
    \authors\par
    {\small\href{mailto:jake@coinfund.io}{\texttt{jake@coinfund.io}}\par}
    \medskip
    11 December 2026
  \end{center}}
\makeatother

\begin{document}

\maketitle

\begin{abstract}
We give a self-contained, elementary combinatorial proof of Thomass\'e's
2005 conjecture that every finite oriented graph of minimum outdegree
$d\ge 1$ contains a directed path of length $2d$. Regular tournaments on $2d+1$
vertices show that the bound is sharp. Cheng and Keevash published a proof
of the $3d/2$ bound, and Ren, Xue and Yang obtained
$2d-O(d\log\log d/\log d)$ for sufficiently large $d$. We vary the end of
a path while keeping fixed the set of vertices covered by the path and a
collection of disjoint cycles. An arc from the end can join a cycle to
the path or cut off a suffix as a cycle. If every path were shorter than
$2d$, these moves would force more missing arcs along the remaining
cycles than the minimum outdegree allows.
\end{abstract}

\section{Introduction}

In a finite nonempty digraph without loops or parallel arcs, a longest
directed path contains every outneighbor of its last vertex. Thus
minimum outdegree $d$ guarantees a path of at least $d$ arcs. The
complete digraph on $d+1$ vertices, with both arcs between each pair,
attains this bound. At Oberwolfach in 2005, St\'ephan Thomass\'e asked
whether forbidding opposite arcs doubles the guarantee~\cite{thomasse}.

\begin{theorem}[Thomass\'e's conjecture]
For every integer $d\ge1$, every finite nonempty oriented graph of
minimum outdegree at least $d$ contains a directed path of length $2d$.
\end{theorem}

The bound is sharp. Place $2d+1$ vertices in cyclic order and draw an
arc from each to the next $d$ vertices. Every vertex has outdegree $d$,
and the path in cyclic order uses all $2d+1$ vertices.

\subsection*{Earlier work}
The question appears as Problem~70 in Appendix~A of Bondy and
Murty~\cite{bm}. At Oberwolfach, Thomass\'e also proposed a lower
bound of $(g-1)d$ for digraphs of minimum outdegree $d$ and directed
girth $g$, the length of a shortest directed cycle~\cite{thomasse}.
The two bounds agree when $g=3$. Bai and Manoussakis~\cite{bai}
gave counterexamples to the girth bound for every even $g\ge4$, and
Cheng and Keevash~\cite{ck} extended the construction to every $g\ge4$.
The $2d$ bound applies to oriented graphs of every girth.

Jackson~\cite{jackson} proved the $2d$ bound in 1981 under the
additional hypothesis of minimum indegree at least $d$. For minimum
outdegree alone, the Oberwolfach record~\cite{thomasse} credits
Thomass\'e with a $3d/2$ bound in an unpublished communication from
2002. Cheng and Keevash~\cite{ck} published a proof in 2024.
Lelarge~\cite[slide~28]{lelarge} reported the sharp bound for
$1\le d\le7$. The LLM4Rocq project~\cite{rocq} gives formal proofs
for $d=4,5,6,7$. For sufficiently large $d$, Ren, Xue and
Yang~\cite{rxy} obtained $2d-O(d\log\log d/\log d)$ by bounding
the loss of outdegree when a longest cycle is deleted.

\subsection*{Notation}
Throughout, $G=(V,E)$ is a finite nonempty \emph{oriented graph}.
Its arcs are ordered pairs of distinct vertices, and no pair occurs in
both directions. We say $u$ \emph{hits} $v$ and write $u\to v$ if $(u,v)\in E$.
Otherwise $u$ \emph{misses} $v$. For $B\subseteq V$, let $d_B(u)$ count
the \emph{outneighbors} of $u$ in $B$, that is, the vertices $v\in B$
with $u\to v$. The \emph{outdegree} of $u$ is $d_V(u)$.

A \emph{path} $P=(v_0,\ldots,v_\ell)$ consists of distinct vertices
with $v_i\to v_{i+1}$ for $0\le i<\ell$. Its \emph{start} is $v_0$
and its \emph{end} is $v_\ell$. A single vertex is a path of length
zero. A \emph{cycle} consists of $r\ge3$ distinct vertices in cyclic
order with an arc from each to the next. For a path or cycle $H$,
write $V(H)$ for its vertex set. Its \emph{length} counts arcs and
its \emph{order} $|H|$ counts vertices. Thus $P$ has length $\ell$
and order $\ell+1$. A cycle of length $r$ has order $r$.

\subsection*{Idea of the proof}
We first cover $2d+1$ or more vertices by a path and disjoint cycles.
A \emph{switch} changes the path end without changing the set of
covered vertices.
The key estimate, Lemma~\ref{lem:bound}, finds an end with few
outneighbors among the vertices we are free to rearrange.

If no path has $2d+1$ vertices, we use this estimate to force an arc
back to a fixed part of the path. Two paths can then enter the remaining
cycles. We pair their entrances so that each pair accounts for a
different missing arc at a single vertex. This gives the contradiction
and replaces the interval count in the first version~\cite{brukhman}.

\section{Switches and endpoints}

\begin{definition}[Configuration]\label{def:configuration}
Let $X\subseteq V$. A \emph{configuration of $G$ on $X$} is a pair
$\Gamma=(P,\mathcal C)$, where $P$ is a path in $G$ and
$\mathcal C=\{C_1,\ldots,C_m\}$ is a collection of cycles in $G$,
possibly empty, with
\[
  X=V(P)\sqcup\bigsqcup_{i=1}^m V(C_i).
\]
Its \emph{support} is $X$, its order is $|X|$, and its \emph{start}
and \emph{end} are those of $P$.
\end{definition}

Let $s$ and $h$ be the start and end. Each $y\in X\setminus\{s\}$
has a \emph{predecessor} $x$, the vertex immediately before $y$
on its path or cycle. Given $h\to y$,
a \emph{switch into $y$} replaces $x\to y$ by $h\to y$, making $x$
the new end. If $y$ lies on a cycle, the switch \emph{opens} the
cycle at $y$ and appends it to the path. If $y$ lies on the path,
the switch closes the suffix from $y$ into a cycle. Switching into $y$
again reverses the move. The diagram circles the end and highlights
the arc into $y$.
\[
\begin{tikzpicture}[
    vertex/.style={circle,fill=black,inner sep=0pt,minimum size=3.4pt,
                   outer sep=2.6pt},
    every label/.style={font=\small,inner sep=1pt},
    arc used/.style={-{Stealth[length=4.3pt,width=3.5pt]},line width=.5pt},
    changed arc/.style={arc used,draw=blue!50!black,line width=1.05pt},
  ]
  \foreach \panel/\offset in {left/0,right/7.1} {
    \begin{scope}[xshift=\offset cm]
      \node[vertex,label=below:$s$] (\panel-s) at (0,0) {};
      \node[vertex,label=below:$h$] (\panel-h) at (1.05,0) {};
      \node[vertex,label=below:$y$] (\panel-y) at (2.15,0) {};
      \node[vertex,label=above:$z$] (\panel-z) at (3.02,.82) {};
      \node[vertex,label=below:$x$] (\panel-x) at (3.89,0) {};
      \draw[arc used] (\panel-s) -- (\panel-h);
      \draw[arc used] (\panel-y) -- (\panel-z);
      \draw[arc used] (\panel-z) -- (\panel-x);
    \end{scope}
  }
  \draw[changed arc] (left-x) -- (left-y);
  \draw[changed arc] (right-h) -- (right-y);
  \draw[line width=.55pt] (left-h.center) circle[radius=3.8pt];
  \draw[line width=.55pt] (right-x.center) circle[radius=3.8pt];
  \draw[{Stealth[length=4pt]}-{Stealth[length=4pt]},line width=.5pt]
    (4.62,.22) -- node[above=3pt,font=\footnotesize] {switch into $y$} (6.37,.22);
\end{tikzpicture}
\]

For an integer $a\ge2$, call a cycle \emph{long} if its order exceeds $a$.
Fix a configuration on $S$ with start $s$ and only long cycles.
Allow any switch that keeps all cycles long. A configuration is
\emph{reachable} if we obtain it by zero or more such switches.
Let $R$ be the set of reachable ends and $Q$ the set of vertices
whose predecessor can change. If only the two configurations in
the diagram are reachable, $R=\{h,x\}$ and $Q=\{y\}$.

In any reachable configuration with end $h$, the predecessors of
vertices in $Q$ are precisely $R\setminus\{h\}$. Indeed, whenever
a predecessor changes, the old and new predecessors are both in $R$.
Conversely, if $x\in R\setminus\{h\}$, its outgoing arc $x\to y$
is absent in a configuration ending at $x$, so $y\in Q$.
Thus $|Q|=|R|-1$.

\begin{lemma}[Endpoint bound]\label{lem:bound}
Some reachable end $h$ satisfies
\[
  2d_S(h)\le |S|+a-2.
\]
If every reachable end misses the start, the bound improves by one.
\end{lemma}

\begin{proof}
Put $B=Q\cup\{s\}$, omitting $s$ if every reachable end misses it.
In each reachable configuration, every outneighbor of the end that
lies in $S\setminus B$ is among the last $a$ vertices of the path. Otherwise we could switch into it,
putting it in $Q$.

Choose $h\in R$ minimizing $d_B(h)$ and put $i=|R\cap B|$. Then
\[
  2d_B(h)\le 2|B|-i,
\]
with equality only if $h$ hits all of $B$. Indeed, if $i>0$, some
vertex of $R\cap B$ has at most $(i-1)/2$ outneighbors there by
averaging, and at most $|B|-i$ elsewhere in $B$.

Let $Z$ be the outneighbors of $h$ in $S\setminus B$. In a reachable
configuration ending at $h$, mark $Z$ and the vertex following each member
of $Z\cap R$. These extra marks lie in $Q$, so all
$M=|Z|+|Z\cap R|$ marks are distinct. The end misses itself and its
predecessor, if present, so the last position is unmarked and $M\le a-1$.
If $M=a-1$, the penultimate position must carry an extra mark.
Then $h$ misses a vertex of $B$, so the bound on $2d_B(h)$ is strict.
In either case,
\begin{equation}\label{eq:count}
\begin{aligned}
  2d_S(h)&=2d_B(h)+M+|Z\setminus R|\\
  &\le 2|B|-i+a-2+|S\setminus(R\cup B)|\\
  &=|S|+a-2+|B|-|R|.
\end{aligned}
\end{equation}
Here $|B|=|R|$, or $|B|=|R|-1$ if we omitted $s$.
\end{proof}

\section{Forcing a return arc}

A path of length greater than $2d$ can be truncated. Suppose then
that every vertex has at least $d$ outneighbors but every path has
at most $2d$ vertices. We may assume $G$ is strongly connected.
Indeed, restrict to a smallest nonempty set closed under taking
outneighbors. For any vertex $v$ in this set, the vertices reachable
from $v$ form a nonempty closed subset and hence exhaust the set.

Call a configuration \emph{large} if its order exceeds $2d$.
To see that one exists, take a configuration of maximum order, with
support $X$. In any configuration on $X$, all outneighbors of the end
lie in $X$, since otherwise we could extend the path. If disjoint cycles
cover $X$, deleting the outgoing cycle arc of any vertex makes it
a path end. Thus $d|X|\le\binom{|X|}{2}$, so $|X|>2d$. Otherwise
every end misses its start, since closing the path would give a cycle
cover. All cycles have order at least three, so
Lemma~\ref{lem:bound} with $a=2$ gives $2d\le |X|-1$.

Every large configuration contains a cycle. Let $a$ be the largest
possible order of a shortest cycle in a large configuration. Call a
configuration \emph{admissible} if all its cycles are long, that is,
of order greater than~$a$. By our choice of $a$, every admissible
configuration has order at most $2d$.

Among large configurations $(P_0,\mathcal C_0)$ with all cycles of
order at least $a$, choose one maximizing $|W|$, where
\[
  W=V(P_0)\sqcup\bigsqcup_{\substack{C\in\mathcal C_0\\|C|>a}} V(C).
\]
Fix a cycle $F\in\mathcal C_0$ of order $a$ and put $b=2d-a$.
We use two consequences of these choices.

\begin{itemize}
\item In any admissible configuration on $W$, the end has all its
outneighbors in $W$. Indeed, combine this configuration with the
fixed cycles of order $a$. An arc from the end leaving $W$ would
let us append a new vertex or open and append one of these cycles.
Either move gives a large configuration with a larger $|W|$.
\item Disjoint long cycles in $W$ cover at most $b$ vertices.
Indeed, opening $F$ as a path alongside them gives an admissible
configuration.
\end{itemize}

\begin{lemma}[Return arc]\label{lem:return}
We can choose an admissible configuration on $W$ whose path $P$
ends at a vertex $h$ with an outneighbor on $P$, so that
\[
  |U|\le b<|U|+|J|,\qquad |J|\le a,
\]
where $U=W\setminus V(P)$ and $J$ is the cycle formed by returning
from $h$ to its first outneighbor in the order of $P$.
\end{lemma}

\begin{proof}
Start with the path and long cycles on $W$. Trim vertices from the
front of the path until the remaining support $S$ has at most $b+1$
vertices. The second observation ensures that the path is still nonempty.
We chose $b+1$ so that Lemma~\ref{lem:bound} gives an end $h$ with
\[
  2d_S(h)\le |S|+a-2\le 2d-1.
\]
Switches preserve the start, so we can reattach the trimmed vertices
to obtain $P$. By the first observation, all outneighbors of $h$ lie
in $W$, hence at least one lies in the trimmed prefix. That prefix
is therefore nonempty, so $|S|=b+1$.

Now $U$ and $J$ together cover $S$ and at least one trimmed vertex.
Since $U$ is covered by long cycles, the second observation gives
$|U|\le b$ and rules out a long $J$.
\end{proof}

Fix this configuration. If $U$ were empty, a shortest path from $F$
to $J$ would join an opening of $F$ to an opening of $J$. Such a path
exists by strong connectivity and meets the two cycles only at its
ends. The joined path would have at least $a+|J|>2d$ vertices.
Thus $U$ contains a long cycle, so $a<|U|\le 2d-a$.

\section{Two ways into the cycles}

Let $D$ be a longest path outside $W$, with end $t$. Opening $F$
shows that $|D|\ge a$. From any vertex of $P$ we can visit at least
$|J|$ vertices without leaving $P$. We follow $P$ to $J$ and then
traverse $J$ up to the vertex preceding our point of entry.
Thus $t$ misses $P$, since otherwise $D$ could continue into $P$
and, with the cycles on $U$, cover at least $a+|J|+|U|>2d$ vertices.

By maximality of $D$, every outneighbor of $t$ off $D$ lies in $U$.
Likewise every outneighbor of $h$ off $P$ lies in $U$ by the first
observation on $W$. We obtain two sets of \emph{entrances},
\[
  A=\{\alpha\in U:t\to\alpha\},\qquad
  Y=\{\beta\in U:h\to\beta\}.
\]
For $\beta\in Y$, write $p_\beta$ for its predecessor on its cycle
in $U$. Put $k=d-a$, which is positive since $a<2d-a$.

\begin{lemma}[Entrance counts]\label{lem:counts}
Both $A$ and $Y$ have at least $k+2$ vertices. For each $\beta\in Y$,
$p_\beta$ misses at most $k$ vertices of $U$.
\end{lemma}

\begin{proof}
No arc from $h$ back along $P$ closes a long cycle, by the choice of $J$.
Nor can an arc from $t$ back along $D$ close one. Such a cycle, the
cycles on $U$ and an opening of $J$ would form a large admissible
configuration.
Each end can hit only the last $a$ vertices of its own path and
misses the last two. Thus it has at least $d-(a-2)=k+2$ outneighbors
in $U$.

Switch from $h$ into $\beta$. The new end $p_\beta$ has all its
outneighbors in $W$. If it hits $z$ on $P$, the suffix of $P$ from
$z$ and the opened cycle of $\beta$ form a long cycle. Together
with the other cycles on $U$ it covers at most $b$ vertices.
Thus every outneighbor of $p_\beta$ lies in $U$ or among the last
$b-|U|$ vertices of $P$. Among these $b$ vertices it misses at most
$b-d=k$.
\end{proof}

Call $w\in U$ a \emph{common end} if two admissible configurations
on $U$, one starting in $A$ and one in $Y$, both end at $w$.
The two configurations may coincide.

\begin{lemma}[Common ends]\label{lem:common}
Every common end $w$ satisfies $d_U(w)\ge d$. In particular,
$A\cap Y=\emptyset$.
\end{lemma}

\begin{proof}
Prepend $P$ to the path starting in $Y$. This gives an admissible
configuration on $W$, so all outneighbors of $w$ lie in $W$.
Now prepend $D$ to the path starting in $A$. If $w$ hits $P$,
we can continue for at least $|J|$ more vertices. Counting the
remaining cycles gives an admissible configuration on at least
$a+|U|+|J|>2d$ vertices, a contradiction. Thus all outneighbors of
$w$ lie in $U$.

If $\alpha\in A\cap Y$, open its cycle at $\alpha$. Every reachable
end is common, yet Lemma~\ref{lem:bound} gives one with
$2d_U(w)\le |U|+a-2<2d$.
\end{proof}

\section{Pairing the entrances}

We will discard one entrance from each set at a time. The aim is to
make the predecessor of every remaining member of $Y$ miss at least
one vertex of each discarded pair.

\begin{lemma}[Order of the entrances]\label{lem:order}
Suppose $\alpha\in A$, $\beta\in Y$ and $p_\beta\to\alpha$.
Then $\alpha$ and $\beta$ lie on the same cycle. If $\gamma\in Y$
lies strictly between $\alpha$ and $\beta$ in its directed order,
then $p_\gamma$ misses $\beta$.
\end{lemma}

\begin{proof}
Cut the cycle arcs entering $\alpha$ and $\beta$. This gives two
paths $K,H$ and leaves the other cycles intact. Let $K$ be the path
ending at $v=p_\beta$. Since $v$ has arcs to both starts, we can
join the paths in the order $KH$. We seek an end with fewer than
$d$ outneighbors in $U$, which by Lemma~\ref{lem:common} cannot
be common.

Apply the switches of Lemma~\ref{lem:bound} to this path with one
variation. Never switch into either start $\alpha,\beta$, and keep
$v$ immediately before the second start. When a switch would detach
a long suffix $MH$ containing $v$, write $K=LM$. Open the resulting
cycle at the start of $H$ and put it before $L$. The move is
\[
    (LM)H
    \quad\longmapsto\quad
    \underbrace{HM}_{\text{new }K}\,\underbrace{L}_{\text{new }H}.
\]
Here $H$ enters $M$ by the switching arc and $v$ enters $L$ by its
arc to the old first start. This exchanges the two starts. Each
time $K$ changes, its new order is $|MH|>a$.

Let $R$ again be the reachable ends and $Q$ the vertices \emph{outside}
$\{\alpha,\beta\}$ whose predecessor can change. Outside these starts
a switch changes only the predecessor of its target. Also, $v$ is
never an end. Thus the predecessors of $Q$ are still exactly $R$
minus the current end.

Put $B=Q\cup\{\alpha,\beta\}$. Every outneighbor of the end in
$U\setminus B$ lies among the last $a$ vertices of $KH$, since
otherwise we could switch into it. Hence~\eqref{eq:count} applies with
$|B|=|R|+1$, giving a reachable end $w$ with
\[
  2d_U(w)\le |U|+a-1<2d.
\]
Write $KH$ for the resulting path. If $|K|>a$, we could keep $KH$
or close $K$ into a long cycle and keep $H$. This gives both starts
the end $w$, a contradiction. Hence $|K|\le a$ and $K$ has never
changed. Had the cuts
been on different cycles, $K$ would have been the whole opened cycle
of $\beta$. Thus the cuts are on one cycle, $K$ runs from $\alpha$
to $p_\beta$, and $H$ starts at $\beta$.

For an intervening $\gamma$, split $K=K_1K_2$ just before $\gamma$.
If $p_\gamma\to\beta$, both
\[
   \underbrace{K_1K_2H}_{\text{starts at }\alpha}
   \qquad\text{and}\qquad
   \underbrace{K_2K_1H}_{\text{starts at }\gamma}
\]
are paths ending at $w$. The second uses $v\to\alpha$ and
$p_\gamma\to\beta$. Again $w$ would be common.
\end{proof}

\begin{proof}[Proof of the theorem]
Both sets have at least $k+2$ members by Lemma~\ref{lem:counts}.
Discard $k+1$ pairs as follows. Choose any remaining $\alpha\in A$.
Among remaining $\beta\in Y$ with $p_\beta\to\alpha$, take the last
one encountered going around the cycle from $\alpha$. If there is
none, take any remaining $\beta\in Y$. Discard $\alpha$ and $\beta$.

Fix a surviving $\gamma\in Y$. For every discarded pair $(\alpha,\beta)$, either $p_\gamma$ misses $\alpha$
or $\gamma$ was eligible and preceded $\beta$ in the cyclic order.
In the latter case $p_\gamma$ misses $\beta$ by Lemma~\ref{lem:order}.
Since $A$ and $Y$ are disjoint, so are the discarded pairs. Thus
$p_\gamma$ misses at least $k+1$ vertices of $U$, contradicting
Lemma~\ref{lem:counts}.
\end{proof}

\section*{Formal verification}
The theorem and its sharpness have been formalized in Lean~4.
The \href{https://github.com/jbrukh/thomasse-path-conjecture/tree/version-3/lean}{Lean files}
in the project repository~\cite{repository} include a guide to the
lemmas above and instructions for replaying the proof in the Lean kernel.

\section*{Acknowledgment}
The author used OpenAI's \mbox{GPT-6 Astra} and \mbox{GPT-6.2 Astra}
to help develop and check the argument, and Codex to help revise the
manuscript and formalize the proof. The author is responsible for the
final manuscript.

\end{document}